\documentclass[12pt, a4paper]{amsart}

\usepackage{amscd, amsmath, amssymb}
\usepackage{fullpage}
\usepackage{mathrsfs,epsfig}
\usepackage{float}
\usepackage{matlab-prettifier}
\theoremstyle{plain}
\newtheorem{thm}{Theorem}[section]
\newtheorem{lem}[thm]{Lemma}

\theoremstyle{definition}

\newtheorem{ex}[thm]{Example}

\numberwithin{equation}{section}

\newcommand{\R}{\mathbb{R}}
\newcommand{\N}{\mathbb{N}}
\newcommand{\norm}[1]{\|#1\|_\infty}

\usepackage{color}

\begin{document}
\title[Urysohn integral equations]{Eigenvalues of Urysohn integral equations with functional terms} 

\date{}

\author[G. Infante]{Gennaro Infante}
\address{Gennaro Infante, Dipartimento di Matematica e Informatica, Universit\`{a} della
    Calabria, 87036 Arcavacata di Rende, Cosenza, Italy}
\email{gennaro.infante@unical.it}

\author[G. A. Veltri]{Giuseppe Antonio Veltri}
\address{Giuseppe Antonio Veltri, Dipartimento di Scienze Matematiche e Informatiche, Scienze Fisiche e Scienze della Terra, Universit\`{a} degli Studi di Messina, 98100 Messina, Italy}
\email{giuseppe.veltri@studenti.unime.it}

\begin{abstract}
    In this paper we study eigenvalue problems for nonlinear Urysohn-type integral equations in the presence of functional terms.
    By means of a Birkhoff--Kellogg type theorem, we establish conditions for the existence of a positive and a negative eigenvalue with corresponding eigenfunctions of prescribed norm.
    We also provide localization estimates for the eigenvalues in terms of this norm. Our results are illustrated by two examples, the second involving a Neumann boundary value problem with a sign-changing Green's function and a sign-changing nonlinearity.
\end{abstract}



\maketitle

\section{Introduction}
Urysohn integral equations, that is, equations of the form
\begin{equation}\label{Urysohn-equation-intro}
    u(t) = h(t) + \int_a^b \Phi(t,s,u(s))\, ds,
\end{equation}
are a classical subject in nonlinear functional analysis, also
in view of their occurrence in the mathematical modelling of
problems in science. We refer the reader to the monographs~\cite{BMV, Zabrejko}
and the recent papers~\cite{ElSayedElBaryDarwish, Remogna}.

The particular case $h(t)\equiv 0$ and
$\Phi(t,s,u)=k(t,s)f(s,u)$ leads to the well-studied class
of nonlinear Hammerstein integral equations, which occur
naturally in the study of the solvability of several classes
of boundary value problems (BVPs).

The solvability of \eqref{Urysohn-equation-intro} and of related
equations has been studied by means of a variety of fixed point
tools and in different functional settings. For example,
Joshi~\cite{Joshi} worked within the theory of abstract
Hammerstein operators and obtained existence results in
$L^2(\Omega)$. O'Regan~\cite{ORegan} established existence
principles for Volterra and Urysohn equations in Banach spaces
by means of a Leray--Schauder-type nonlinear alternative for
Darbo maps, while Darwish~\cite{Darwish03} used the
Schauder--Tychonoff theorem to study a Urysohn--Volterra equation
in a locally convex space.

The existence of positive solutions was investigated by
Horvat-Marc, Sabo and Toader~\cite{HorvatMarc}, who applied
a Krasnosel'skii-type compression--expansion theorem for
M\"onch operators to Urysohn equations. Bana\'s~\cite{Banas}
used the measure of weak noncompactness to obtain integrable
and monotonic solutions of Hammerstein and Urysohn equations
in $L^1$, whereas El-Sayed, El-Bary and
Darwish~\cite{ElSayedElBaryDarwish} obtained analogous results
for Urysohn equations by means of the strong Hausdorff measure
of noncompactness.

Functional and perturbed Urysohn equations in $L^1$ were
treated in~\cite{Darwish12,Ibrahim}, nondecreasing solutions
of quadratic and cubic Urysohn-type equations were studied
in~\cite{Awad,ElSayedRzepka}, and Urysohn equations in
$L^p(\mathbb{R}^N)$ were considered in~\cite{ElSayedElBorai}.
These studies have also been extended to coupled systems
of Urysohn-type equations~\cite{ElSayedMohamedAziz}
and to fuzzy Urysohn equations~\cite{DarwishKashkari}.

Regarding the numerical approximation of solutions of
Urysohn equations, we recall, for instance, that Singh,
Nelakanti and Kumar~\cite{Singh} employed the Adomian
decomposition method, while Remogna, Sbibih and
Tahrichi~\cite{Remogna} proposed a superconvergent
Nystr\"om method based on spline quasi-interpolants.

Eigenvalue problems for Urysohn operators have also been
studied. Franco, Infante and O'Regan~\cite{FraInfOre}
employed topological tools, namely fixed point index
theory and the Birkhoff--Kellogg theorem, to obtain
positive or nontrivial solutions and to establish
conditions for the existence of an interval of positive
eigenvalues, as well as of a positive eigenvalue with
a corresponding nontrivial or positive eigenfunction.

The use of the Birkhoff--Kellogg theorem in the presence
of functional terms was recently explored
in~\cite{InfVel,Vel} for Hammerstein integral equations
with a non-negative kernel and a sign-changing
nonlinearity.

One motivation for considering equations of this type
comes from the study of BVPs. Indeed, a differential
problem involving a functional term can often be
rewritten as a Hammerstein integral equation of the form
\begin{equation}\label{parameter_HE}
    u(t) = \lambda \int_{0}^{1} k(t, s) f(s, u(s), H[u]) \, ds,
\end{equation}
where $k$ is the Green's function associated with the BVP
and $H$ is a suitable functional. In applications, the
Green's function $k$ may change sign, and so may the
nonlinear term $f$, as illustrated in Section~\ref{SecEx}.
This motivates the study of eigenvalue problems in a
setting where positivity assumptions need not be imposed.

In the present paper, we consider the more general
class of Urysohn integral equations of the form
\begin{equation}\label{parameter_UE}
    u(t) = \lambda \int_{0}^{1} \Phi(t, s, u(s), H[u]) \, ds.
\end{equation}
Here we extend the study of eigenvalue problems in
the presence of functional terms beyond the Hammerstein
setting, by allowing a more general Urysohn kernel.

In Section~\ref{SecTh}, by means of the Birkhoff--Kellogg
theorem~\cite{AdPV}, we extend the theoretical result
developed in~\cite{InfVel} to equations of the form
\eqref{parameter_UE}. We establish conditions for the
existence of eigenpairs $(\lambda,u)$, with $\lambda$
of either sign and $u$ of prescribed norm, and provide
estimates for the corresponding eigenvalues.

In Section~\ref{SecEx}, we discuss the existence of
eigenpairs for Neumann BVPs of the form
\begin{equation*}%\label{general_Neumann_intro}
    \begin{cases}
        u''(t)+\omega^2 u(t)=\lambda f(t,u(t),H[u]), & t \in (0,1),\\
        u'(0)=u'(1)=0,
    \end{cases}
\end{equation*}
with $\omega>0$ and $\omega\neq n\pi$ ($n\in\N$).
Eigenvalue problems of this form were recently
studied in~\cite{Vel} for $\omega\in(0,\pi/2]$, a range
in which the associated Green's function is non-negative.
Here we illustrate the applicability of our results
also in the presence of a sign-changing Green's function.
For this purpose, we focus on the value $\omega=10\pi/9$,
with specific choices of $f$ and $H$, complementing
the results in~\cite{Vel} and illustrating how the
theoretical estimates for the eigenvalues can be
computed explicitly.

\section{On the eigenpairs for the Urysohn equation}\label{SecTh}

We study the eigenvalue problem for the nonlinear Urysohn equation
\begin{equation}\label{Urysohn equation}
    u(t) = \lambda \int_0^1 \Phi(t, s, u(s), H[u]) \, ds =: \lambda Tu(t),
\end{equation}
which includes Hammerstein integral equations of the form~\eqref{parameter_HE}, allowing both $k$ and $f$ to change sign.
In what follows, for a normed space $(X,\| \ \|_X)$, we set $B_\rho(X) := \{x \in X \mid \|x\|_X < \rho\}$. Throughout this section, we work in the Banach space $(C[0,1],\norm{\ })$ and set, for brevity,
\[
B_\rho := B_\rho(C[0,1]).
\]
We recall the following Birkhoff--Kellogg theorem.
\begin{thm}[\cite{AdPV}, Theorem 10.2]\label{B-K Theorem}
    Let $X$ be an infinite-dimensional real Banach space, and let 
    $\hat{F} : \overline{B}_\rho(X) \to X$ be a completely continuous operator such that
    \begin{equation*}
        \inf_{x \in \partial B_\rho(X)} \|\hat{F}(x)\| > 0.
    \end{equation*}
    Then there exist $\lambda_+>0,\lambda_-<0 \in \Lambda_\rho(\hat{F})$, where 
    \[
    \Lambda_\rho(\hat{F}):=\{ \lambda \in \mathbb{R} \mid \text{there exists } x \in \partial B_\rho(X) \text{ such that } \hat{F}(x) = \lambda x \}.
    \]
\end{thm}

We now state and prove our main theorem, which extends a result in~\cite{InfVel} to equation~\eqref{Urysohn equation}, establishing the existence of eigenpairs and providing estimates for the eigenvalues.
\begin{thm}\label{main_thm}
    Let $\rho>0$ and assume that the following conditions hold:
    \begin{enumerate}
        \item[$(h_1)$] $H: \overline{B_\rho} \to \R$ is a continuous operator and there exist $\underline{H_\rho}, \overline{H_\rho} \in \R$ such that
        \[
        \underline{H_\rho} \leq H[u] \leq \overline{H_\rho},
        \]
        for every $u \in \overline{B_\rho}$.
        \item[$(h_2)$] $\Phi:K_\rho\to\R$ is continuous, where $K_\rho:=[0,1]^2\times[-\rho,\rho]\times[\underline{H_\rho},\overline{H_\rho}]$.
        \item[$(h_3)$] There exist two continuous functions $\underline{\Phi_\rho},\overline{\Phi_\rho}: [0,1]^2 \to \R$ 
        such that
        \[
        \underline{\Phi_\rho}(t,s) \leq \Phi(t,s,u,v) \leq \overline{\Phi_\rho}(t,s),
        \]
        for every $(t,s,u,v) \in [0,1]^2 \times [-\rho,\rho] \times [\underline{H_\rho}, \overline{H_\rho}]$.
        \item[$(h_4)$] Define
        \[
        \underline{F}_{\rho}(t) := \int_{0}^{1} \underline{\Phi}_{\rho}(t, s) \, ds, \quad 
        \overline{F}_{\rho}(t) := \int_{0}^{1} \overline{\Phi}_{\rho}(t, s) \, ds,
        \]
        and assume that at least one of the following holds:
        \begin{itemize}
            \item[$(a)$] There exists $t_{\rho} \in [0,1]$ such that $\overline{F}_{\rho}(t_{\rho}) < 0$.
            \item[$(b)$] There exists $t_{\rho} \in [0,1]$ such that $\underline{F}_{\rho}(t_{\rho}) > 0$.
        \end{itemize}
    \end{enumerate}
    Then there exist at least two eigenpairs $(\lambda^+_{\rho}, u^+_{\rho}),(\lambda^-_{\rho}, u^-_{\rho})$, with $\lambda_\rho^+>0, \lambda_\rho^-<0$ and $\norm{u_\rho^\pm}=\rho$, satisfying equation~\eqref{Urysohn equation}. Moreover, the following estimates hold:
    \begin{itemize}
        \item If $(a)$ holds,
        \[
        \frac{\rho}{\max\{\norm{\underline{F_\rho}},\norm{\overline{F_\rho}}\}} \leq |\lambda_\rho^\pm| \leq -\frac{\rho}{\overline{F_\rho}(t_\rho)}.
        \]
        \item If $(b)$ holds,
        \[
        \frac{\rho}{\max\{\norm{\underline{F_\rho}},\norm{\overline{F_\rho}}\}} \leq |\lambda_\rho^\pm| \leq \frac{\rho}{\underline{F_\rho}(t_\rho)}.
        \]
    \end{itemize}
\end{thm}

\begin{proof}
    To establish the existence of the eigenpairs, we apply Theorem~\ref{B-K Theorem}. We first verify that the operator $T:\overline{B_\rho} \to C[0,1]$ is completely continuous. To apply the Arzelà--Ascoli theorem, we show that, for any sequence $\{u_n\}_n \subset \overline{B_\rho}$, the family $\{Tu_n\}_n$ is uniformly bounded and equicontinuous.\\
    By $(h_1)$, $H[u_n] \in [\underline{H_\rho}, \overline{H_\rho}]$ for each $n \in \N$, hence $\Phi(t,s,u_n(s),H[u_n])$ is well defined, as is $Tu_n$. Moreover, by the continuity of $\Phi$ on $K_\rho$, for every $t \in [0,1]$ we have
    \[
    |Tu_n(t)| \leq \int_0^1 |\Phi(t,s,u_n(s),H[u_n])|\,ds \leq \max_{K_\rho} |\Phi|,
    \]
    so that, taking the supremum over $t\in[0,1]$, we see that $\{Tu_n\}_n$ is uniformly bounded by $\max_{K_\rho} |\Phi|$.\\
    Since $K_\rho$ is compact and $\Phi$ is continuous, $\Phi$ is uniformly continuous on its domain. Therefore, given $\varepsilon>0$, there exists $\delta>0$ such that
    \[
    |\Phi(t_1,s,u,v)-\Phi(t_2,s,u,v)|<\varepsilon
    \]
    whenever $|t_1-t_2|<\delta$, uniformly in $(s,u,v) \in [0,1]\times[-\rho,\rho]\times[\underline{H_\rho},\overline{H_\rho}]$. It follows that, for every $n \in \N$,
    \[
    |Tu_n(t_1)-Tu_n(t_2)| \le \int_0^1 |\Phi(t_1,s,u_n(s),H[u_n])-\Phi(t_2,s,u_n(s),H[u_n])|\,ds \le \varepsilon,
    \]
    which shows that $\{Tu_n\}_n$ is equicontinuous. By the Arzelà--Ascoli theorem, $T(\overline{B_\rho})$ is relatively compact. Furthermore, the continuity of $H$ and the uniform continuity of $\Phi$ imply that $T$ is continuous. Hence $T$ is completely continuous.
            
    We now show that
    \[
    \inf_{u \in \partial B_\rho} \norm{Tu} > 0.
    \]
    By $(h_3)$, for every $u \in \overline{B_\rho}$ and every $t \in [0,1]$ we have
    \[
    \underline{F_\rho}(t) \leq Tu(t) \leq \overline{F_\rho}(t).
    \]
    If $(a)$ holds, we obtain
    \[
    \norm{Tu} \geq |Tu(t_\rho)| = -Tu(t_\rho) \geq -\overline{F_\rho}(t_\rho)>0.
    \]
    If $(b)$ holds, we obtain
    \[
    \norm{Tu} \geq |Tu(t_\rho)| = Tu(t_\rho) \geq \underline{F_\rho}(t_\rho)>0.
    \]
    In either case, taking the infimum over $u\in\partial B_\rho$ yields
    \[
    \inf_{u \in \partial B_\rho} \norm{Tu} > 0.
    \]
    All the hypotheses of Theorem~\ref{B-K Theorem} are therefore satisfied. Taking the reciprocals of the positive and negative eigenvalues supplied by that theorem yields the desired eigenpairs $(\lambda^+_{\rho}, u^+_{\rho}),(\lambda^-_{\rho}, u^-_{\rho})$, with $\lambda_\rho^+>0, \lambda_\rho^-<0$ and $\norm{u_\rho^\pm}=\rho$ of equation~\eqref{Urysohn equation}.
    
    We now derive the eigenvalue estimates. For every $t \in [0,1]$ we have
    \[
    |Tu^\pm_\rho(t)| \leq \max\{ |\underline{F_\rho}(t)|, |\overline{F_\rho}(t)| \} \leq \max\{ \norm{\underline{F_\rho}}, \norm{\overline{F_\rho}} \},
    \]
    which yields
    \[
    \rho=\norm{u^\pm_\rho} = |\lambda^\pm_\rho| \norm{Tu^\pm_\rho} \leq |\lambda^\pm_\rho| \max\{ \norm{\underline{F_\rho}}, \norm{\overline{F_\rho}} \},
    \]
    that is
    \[
    |\lambda^\pm_\rho| \geq \frac{\rho}{\max\{ \norm{\underline{F_\rho}}, \norm{\overline{F_\rho}} \}}.
    \]
    Moreover, if $(a)$ holds we have
    \[
    \rho=\norm{u^\pm_\rho} = |\lambda^\pm_\rho| \norm{Tu^\pm_\rho} \geq |\lambda^\pm_\rho| |Tu^\pm_\rho(t_\rho)| \geq -|\lambda^\pm_\rho|\overline{F_\rho}(t_\rho).
    \]
    Finally, if $(b)$ holds we have
    \[
    \rho=\norm{u^\pm_\rho} = |\lambda^\pm_\rho| \norm{Tu^\pm_\rho} \geq |\lambda^\pm_\rho| |Tu^\pm_\rho(t_\rho)| \geq |\lambda^\pm_\rho| \underline{F_\rho}(t_\rho),
    \]
    and this concludes the proof.
\end{proof}

\begin{ex}
To illustrate the preceding theorem, we consider the following parameter-dependent Urysohn equation, which is a modified version of an example that appeared in~\cite{FraInfOre}:
\begin{equation}\label{eq_exa_1}
    u(t)=\lambda\int_0^1 \phi(t,s,u(s),H[u])\,ds,
\end{equation}
where
\[
\phi(t,s,u,v) = \frac{\cos\left(\frac{3}{2}\pi s\right)v}{2+t+s+\sin(u)}\quad\text{and}\quad H[u]=\int_0^1 e^{u(y)}\,dy.
\]
Let us fix $\rho>0$. For every $u\in \overline{B_\rho}$, we have
\[
\underline{H_\rho}:=e^{-\rho}
\leq H[u]\leq e^\rho=:\overline{H_\rho}.
\]

For convenience, we set
\[
K_\rho
=
[0,1]^2\times[-\rho,\rho]
\times[\underline{H_\rho},\overline{H_\rho}].
\]
We also introduce $x:=(t,s,u,v)$ and $b:=\frac{3}{2}\pi$.

Moreover, we rewrite the function $\phi(x)$ as
the difference
\[
\phi(x)=\phi_+(x)-\phi_-(x),
\]
where
\[
\phi_+(x):=\max\{0,\phi(x)\} \geq 0 \quad\text{and}\quad \phi_-(x):=-\min\{0,\phi(x)\} \geq 0.
\]
Note that the sign of $\phi$ is determined by the function
\[
g(s)=\cos(bs).
\]
Hence, by setting
\[
g_+(s)=\max\{0,g(s)\} \geq 0 \quad\text{and}\quad g_-(s)=-\min\{0,g(s)\} \geq 0,
\]
we have
\[
\phi_\pm(x) = \frac{g_\pm(s)v}{2+t+s+\sin(u)}.
\]
For every $x \in K_\rho$, we obtain that
\[
\frac{g_\pm(s)e^{-\rho}}{2+t+s+\sin(u)} \leq \phi_\pm(x) \leq \frac{g_\pm(s)e^\rho}{2+t+s+\sin(u)}.
\]
Furthermore, since
\[
0< 2+t+\sin(u) \leq 2+t+s+\sin(u) \leq 3+t+\sin(u),
\]
we obtain
\[
\frac{g_\pm(s)e^{-\rho}}{3+t+\sin(u)} \leq \phi_\pm(x) \leq \frac{g_\pm(s)e^\rho}{2+t+\sin(u)}.
\]
At this point, we distinguish two cases:
\[
0<\rho\leq\frac{\pi}{2} \quad\text{and}\quad \rho>\frac{\pi}{2}.
\]

In the first case, we note that
\[
\sin(u)\in[-\sin\rho,\sin\rho].
\]
This yields
\[
\frac{g_\pm(s)e^{-\rho}}{3+t+\sin\rho} \leq \phi_\pm(x) \leq \frac{g_\pm(s)e^\rho}{2+t-\sin\rho}.
\]
Hence,
\[
\underline{\phi_\rho}(t,s):=
\frac{g_+(s)e^{-\rho}}{3+t+\sin\rho} - \frac{g_-(s)e^\rho}{2+t-\sin\rho}
\leq \phi(x) \leq
\frac{g_+(s)e^\rho}{2+t-\sin\rho} - \frac{g_-(s)e^{-\rho}}{3+t+\sin\rho}
=:\overline{\phi_\rho}(t,s).
\]
Notice that
\[
g(s)\geq0
\quad\text{for }s\in\left[0,\frac13\right],
\]
and
\[
g(s)\leq0
\quad\text{for }s\in\left[\frac13,1\right].
\]
Thus, $\underline{F_\rho}$ and $\overline{F_\rho}$ are given by
\begin{align*}
\underline{F_\rho}(t) &= \int_0^1\underline{\phi_\rho}(t,s)\,ds\\
&= \int_0^{1/3} \frac{g_+(s)e^{-\rho}}{3+t+\sin\rho}\,ds +
\int_{1/3}^1 \frac{-g_-(s)e^\rho}{2+t-\sin\rho}\,ds\\
&= \frac{e^{-\rho}}{3+t+\sin\rho}\int_0^{1/3}\cos(bs)\,ds + \frac{e^\rho}{2+t-\sin\rho}
\int_{1/3}^1\cos(bs)\,ds\\
&= \frac{2}{3\pi} \frac{e^{-\rho}}{3+t+\sin\rho} - \frac{4}{3\pi} \frac{e^\rho}{2+t-\sin\rho}
\end{align*}
and
\begin{align*}
\overline{F_\rho}(t) &= \int_0^1\overline{\phi_\rho}(t,s)\,ds\\
&= \int_0^{1/3} \frac{g_+(s)e^\rho}{2+t-\sin\rho}\,ds + \int_{1/3}^1 \frac{-g_-(s)e^{-\rho}}{3+t+\sin\rho}\,ds\\
&=
\frac{e^\rho}{2+t-\sin\rho}
\int_0^{1/3}\cos(bs)\,ds + \frac{e^{-\rho}}{3+t+\sin\rho} \int_{1/3}^1\cos(bs)\,ds\\
&= \frac{2}{3\pi} \frac{e^\rho}{2+t-\sin\rho} - \frac{4}{3\pi} \frac{e^{-\rho}}{3+t+\sin\rho}.
\end{align*}
We now determine for which values of $\rho \in (0,\pi/2]$ at least one of conditions $(a)$ and $(b)$ of Theorem~\ref{main_thm} holds.

For $(b)$ to hold, there must exist a $t_\rho\in[0,1]$ such that
\[
\underline{F_\rho}(t_\rho)>0,
\]
or equivalently such that
\[
e^{-\rho}(2+t_\rho-\sin\rho) - 2e^\rho(3+t_\rho+\sin\rho)>0.
\]
Define
\[
g_\rho(t) := e^{-\rho}(2+t-\sin\rho) - 2e^\rho(3+t+\sin\rho),
\]
so that, by continuity of $g_\rho$, the existence of such a $t_\rho\in[0,1]$ is equivalent to the condition
\[
\max_{t\in[0,1]}g_\rho(t)>0.
\]
Since
\[
g_\rho'(t)=e^{-\rho}-2e^\rho=e^{-\rho}(1-2e^{2\rho})<0,
\]
it follows that
\[
\max_{t\in[0,1]}g_\rho(t) = g_\rho(0) = e^{-\rho}(2-\sin\rho)-2e^\rho(3+\sin\rho).
\]
Thus, condition $(b)$ holds if and only if
\[
e^{-\rho}(2-\sin\rho) - 2e^\rho(3+\sin\rho)>0,
\]
but this never happens because, for every $\rho \in (0,\pi/2]$,
\[
\begin{cases}
    2e^\rho>e^{-\rho}>0,\\
    3+\sin(\rho)>2-\sin(\rho)>0
\end{cases}
\quad\Rightarrow\quad 2e^\rho(3+\sin\rho) > e^{-\rho}(2-\sin\rho).
\]

For $(a)$ to hold, there must exist a $t_\rho\in[0,1]$ such that
\[
\overline{F_\rho}(t_\rho)<0,
\]
or equivalently such that
\[
e^\rho(3+t_\rho+\sin\rho) - 2e^{-\rho}(2+t_\rho-\sin\rho) < 0.
\]
Define
\[
h_\rho(t) := e^\rho(3+t+\sin\rho) - 2e^{-\rho}(2+t-\sin\rho),
\]
so that, arguing as for $g_\rho$, the existence of such a $t_\rho\in[0,1]$ is equivalent to the condition
\[
\min_{t\in[0,1]}h_\rho(t)<0.
\]
The sign of $h_\rho'(t)=e^{-\rho}(e^{2\rho}-2)$ depends on $\rho$. More precisely,
\[
h_\rho'(t)=e^{-\rho}(e^{2\rho}-2) \geq 0 \iff \rho \geq \log{\sqrt{2}} \approx 0.3466 \in (0,\pi/2].
\]

If $\rho \in (0,\log\sqrt{2})$, then $h_\rho'(t)<0$, hence
\[
\min_{t\in[0,1]}h_\rho(t)=h_\rho(1)=e^\rho(4+\sin\rho) - 2e^{-\rho}(3-\sin\rho).
\]
As a function of $\rho$, $\min_{t\in[0,1]}h_\rho(t)$ is strictly increasing, since
\[
\frac{\partial}{\partial \rho}\left(\min_{[0,1]}h_\rho\right) = e^{\rho}(4+\sin\rho+\cos\rho) + 2e^{-\rho}(3-\sin\rho+\cos\rho) > 0.
\]
Numerical computation gives the unique zero of $\min_{t\in[0,1]}h_\rho(t)$, for $\rho \in (0,\log\sqrt{2})$, at $\rho=\rho_1\approx 0.1568$. Therefore, in the case $\rho \in (0,\log\sqrt{2})$, condition $(a)$ holds if and only if $\rho<\rho_1$.

If $\rho \in [\log\sqrt{2},\pi/2]$, then $h_\rho'(t)\geq0$, hence
\[
\min_{t\in[0,1]}h_\rho(t)=h_\rho(0)=e^\rho(3+\sin\rho) - 2e^{-\rho}(2-\sin\rho).
\]
Thus, in this second subcase, condition $(a)$ holds if and only if
\[
e^\rho(3+\sin\rho) - 2e^{-\rho}(2-\sin\rho)<0,
\]
but this never happens because, for every $\rho \in [\log\sqrt{2},\pi/2]$,
\[
\begin{cases}
    e^\rho \geq \sqrt{2} \geq 2 e^{-\rho} >0,\\
    3+\sin(\rho)>2-\sin(\rho)>0
\end{cases}
\quad\Rightarrow\quad e^\rho(3+\sin\rho) > 2e^{-\rho}(2-\sin\rho).
\]
In summary, for $\rho \in (0,\pi/2]$, we may apply Theorem~\ref{main_thm} for every $\rho \in (0,\rho_1)$. For each such $\rho$, there exist at least two eigenpairs $(\lambda^+_{\rho}, u^+_{\rho}),(\lambda^-_{\rho}, u^-_{\rho})$, with $\lambda_\rho^+>0, \lambda_\rho^-<0$ and $\norm{u_\rho^\pm}=\rho$, satisfying equation~\eqref{eq_exa_1}. Moreover, since only condition $(a)$ holds, we have the estimates
\[
\frac{\rho}{\max\{\norm{\underline{F_\rho}},\norm{\overline{F_\rho}}\}} \leq |\lambda_\rho^\pm| \leq -\frac{\rho}{\min_{t \in [0,1]}\overline{F_\rho}(t)}.
\]
Figure~\ref{fig:eigenplot_exa1} shows numerical approximations of the eigenvalues, obtained using MATLAB, together with the theoretical bounds above.
\begin{figure}
    \centering
    \includegraphics[width=0.5\linewidth]{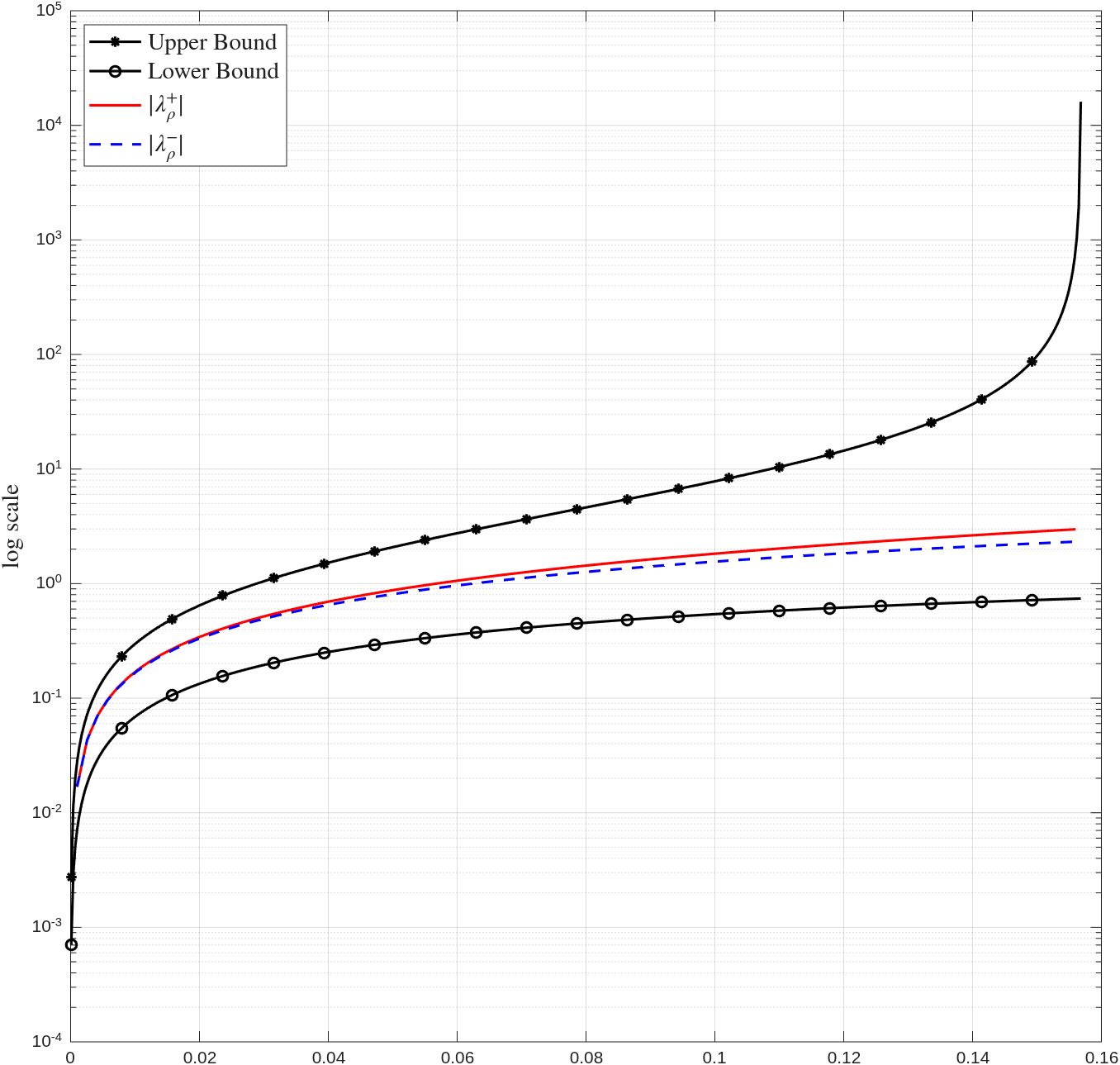}
    \caption{Approximation of the eigenvalues together with the theoretical bounds for $\rho \in (0,\rho_1)$; the $y$-axis is on a logarithmic scale.}
    \label{fig:eigenplot_exa1}
\end{figure}

Consider now the second case, $\rho>\pi/2$. Instead of the preceding bound involving $\sin\rho$, we use the boundedness of the sine function to obtain
\[
\frac{g_\pm(s)e^{-\rho}}{4+t} \leq \frac{g_\pm(s)e^{-\rho}}{3+t+\sin(u)} \leq \phi_\pm(x) \leq \frac{g_\pm(s)e^\rho}{2+t+\sin(u)} \leq \frac{g_\pm(s)e^\rho}{1+t}.
\]
Hence, we have
\[
\underline{\phi_\rho}(t,s):=
\frac{g_+(s)e^{-\rho}}{4+t} - \frac{g_-(s)e^\rho}{1+t}
\leq \phi(x) \leq
\frac{g_+(s)e^\rho}{1+t} - \frac{g_-(s)e^{-\rho}}{4+t}
=:\overline{\phi_\rho}(t,s).
\]
Thus, $\underline{F_\rho}$ and $\overline{F_\rho}$ are given by
\begin{align*}
\underline{F_\rho}(t) &= \int_0^1\underline{\phi_\rho}(t,s)\,ds\\
&= \int_0^{1/3} \frac{g_+(s)e^{-\rho}}{4+t}\,ds +
\int_{1/3}^1 \frac{-g_-(s)e^\rho}{1+t}\,ds\\
&= \frac{e^{-\rho}}{4+t}\int_0^{1/3}\cos(bs)\,ds + \frac{e^\rho}{1+t}
\int_{1/3}^1\cos(bs)\,ds\\
&= \frac{2}{3\pi} \frac{e^{-\rho}}{4+t} - \frac{4}{3\pi} \frac{e^\rho}{1+t}
\end{align*}
and
\begin{align*}
\overline{F_\rho}(t) &= \int_0^1\overline{\phi_\rho}(t,s)\,ds\\
&= \int_0^{1/3} \frac{g_+(s)e^\rho}{1+t}\,ds + \int_{1/3}^1 \frac{-g_-(s)e^{-\rho}}{4+t}\,ds\\
&=
\frac{e^\rho}{1+t}
\int_0^{1/3}\cos(bs)\,ds + \frac{e^{-\rho}}{4+t} \int_{1/3}^1\cos(bs)\,ds\\
&= \frac{2}{3\pi} \frac{e^\rho}{1+t} - \frac{4}{3\pi} \frac{e^{-\rho}}{4+t}.
\end{align*}
As in the first case, we check whether either condition $(a)$ or $(b)$ of Theorem~\ref{main_thm} holds for $\rho > \pi/2$. Condition $(a)$ cannot hold, since
\[
\overline{F_\rho}(t) = \frac{2e^{-\rho}}{3\pi}\left( \frac{e^{2\rho}}{1+t} - \frac{2}{4+t}\right)
\]
and both the factor and the expression in parentheses are positive, since
$\frac{1}{1+t}>\frac{1}{4+t}$ and $e^{2\rho}>e^\pi>2$. Likewise, condition $(b)$ cannot hold, since
\[
\underline{F_\rho}(t) = \frac{2e^{-\rho}}{3\pi}\left( \frac{1}{4+t} - \frac{2e^{2\rho}}{1+t} \right)
\]
and the expression in parentheses is negative. Thus, for $\rho>\pi/2$ and with the above choice of $\underline{\Phi_\rho}$ and $\overline{\Phi_\rho}$, we cannot apply Theorem~\ref{main_thm}.
\end{ex}

\section{Application to Neumann BVPs}\label{SecEx}
Neumann BVPs have been studied by means of a variety of methods. For instance, Bonanno and Pizzimenti~\cite{BonPiz12} and Pizzimenti and Sciammetta~\cite{PizSci10} employed variational methods to study nonlinear Neumann BVPs, while Henderson and Kosmatov~\cite{HenKos15}, Infante, Pietramala and Tojo~\cite{InfPieToj16}, Almansour and Eloe~\cite{AlmEloe},
and Veltri~\cite{Vel} used topological methods. 

In this section, we study Neumann BVPs of the form
\begin{equation}\label{general_Neumann}
    \begin{cases}
        u''(t)+\omega^2 u(t)=\lambda f(t,u(t),H[u]), & t \in (0,1),\\
        u'(0)=u'(1)=0,
    \end{cases}
\end{equation}
with $0<\omega\neq n\pi$ ($n\in\N$), by means of topological methods. In particular, the BVP~\eqref{general_Neumann} can be rewritten as the equivalent Hammerstein integral equation
\begin{equation}\label{general_HIE_Neumann}
    u(t)=\lambda \int_0^1 k(t,s) f(s,u(s),H[u])\, ds,
\end{equation}
after which we may apply Theorem~\ref{main_thm} to~\eqref{general_HIE_Neumann}, regarding it as a particular case of a Urysohn integral equation. Our aim is to illustrate the applicability of our theorem and to complement the study of Neumann BVPs in~\cite{Vel}.

Here $k$ is the Green's function associated with the BVP
\[
\begin{cases}
    u''(t)+\omega^2 u(t)=h(t), & t \in (0,1),\\
    u'(0)=u'(1)=0,
\end{cases}
\]
and is given by
\begin{equation}\label{green_ex}
    k(t,s)=\frac{1}{\omega \sin(\omega)}
    \begin{cases}
        \cos(\omega(1-s))\cos(\omega t), &0\leq t\leq s\leq1, \\
        \cos(\omega(1-t))\cos(\omega s), &0\leq s\leq t\leq1.
    \end{cases}
\end{equation}
We recall the following result from~\cite{InfPieToj16} concerning the sign of the Green's function $k$.
\begin{lem}[Lemma 5.1, \cite{InfPieToj16}]
The following assertions hold.
\begin{enumerate}
\item $k$ is positive for $\omega\in(0,\pi/2)$.
\item $k$ is positive for $\omega=\pi/2$ except at the points $(0,0)$ and $(1,1)$ where it is zero.
\item $k$ is positive on the strip $(1-\pi/(2\omega),\pi/(2\omega))\times [0,1]$ if $\omega\in(\pi/2,\pi)$.
\item If $\omega>\pi$, there is no strip of the form $(a,b)\times [0,1]$ where $k$ is positive.
\end{enumerate}
\end{lem}
The present study complements~\cite{Vel} by allowing a wider range of values of $\omega$. While~\cite{Vel} treats the case $\omega\in(0,\pi/2]$, for which the Green's function is non-negative, here we consider $\omega>0$ with $\omega\notin\{n\pi\mid n\in\N\}$, allowing the Green's function $k$ to change sign. For simplicity, we illustrate the procedure with $\omega=10\pi/9$ and specific choices of $f$ and $H$. The same procedure can be applied to other examples.

\begin{ex}
In this example we want to study the problem
\begin{equation}\label{BVPex}
    \begin{cases}
        u''(t)+\left(\dfrac{10\pi}{9}\right)^2 u(t)=\lambda f(t,u(t),H[u]), & t \in (0,1),\\
        u'(0)=u'(1)=0,
    \end{cases}
\end{equation}
where $f(t,u,v) = \sin(bt) e^u v$, with $b=3\pi/2$, and $H[u]=1/\int_0^1 e^{u(x)}\,dx$.

It is known that \eqref{BVPex} can be rewritten into the equivalent Hammerstein integral equation
\[
u(t)=\lambda \int_0^1 k(t,s) f(s,u(s),H[u])\, ds,
\]
where $k$ is the (sign-changing) Green's function associated with the BVP
\[
\begin{cases}
    u''(t)+\left(\dfrac{10\pi}{9}\right)^2 u(t)=h(t), & t \in (0,1),\\
    u'(0)=u'(1)=0,
\end{cases}
\]
that is \eqref{green_ex} with $\omega=10\pi/9$.

This means that, in this example, we have the function $\Phi:[0,1]^2\times \R^2 \to \R$ defined as
\[
\Phi(t,s,u,v) = k(t,s) f(s,u,v) = k(t,s) \sin(bs) v e^{u}.
\]
Thus, the integral equation is a particular case of~\eqref{Urysohn equation}.

Now we show that $(h_1)$--$(h_3)$ of Theorem~\ref{main_thm} are satisfied for every fixed $\rho>0$.\\
It is immediate that both $H$ and $\Phi$ are continuous. Also, we have that, for every $u \in \overline{B_\rho}$,
\[
\underline{H_\rho} := e^{-\rho} \leq H[u] \leq e^{\rho} =: \overline{H_\rho}.
\]

Now, we have to find the two functions $\underline{\Phi_\rho}$ and $\overline{\Phi_\rho}$. To do so, let us introduce, for any $(t,s) \in [0,1]^2$, the following notation: if $g(\cdot)\equiv \sin(b\, \cdot)$, we set
\begin{align*}
    k_+(t,s)=\max\{0,k(t,s)\}, \quad k_-(t,s)=-\min\{0,k(t,s)\},\\
    g_+(t)=\max\{0,g(t)\}, \quad g_-(t)=-\min\{0,g(t)\}.
\end{align*}
This yields the equalities
\[
g \equiv g_+-g_-, \quad k \equiv k_+-k_-.
\]
This means that
\[
k(t,s)g(s) \equiv k_+(t,s)g_+(s) + k_-(t,s)g_-(s) - k_+(t,s)g_-(s) - k_-(t,s)g_+(s).
\]

Since the four functions $k_+(t,s)g_+(s), k_-(t,s)g_-(s), k_+(t,s)g_-(s)$ and $k_-(t,s)g_+(s)$ are non-negative, for every $(u,v) \in [-\rho,\rho]\times[\underline{H_\rho},\overline{H_\rho}]$ we obtain the inequalities
\[
e^{-2\rho}k_\pm(t,s)g_\pm(s) \leq k_\pm(t,s)g_\pm(s)e^u v \leq e^{2\rho}k_\pm(t,s)g_\pm(s)
\]
and
\[
e^{-2\rho}k_\pm(t,s)g_\mp(s) \leq k_\pm(t,s)g_\mp(s)e^u v \leq e^{2\rho}k_\pm(t,s)g_\mp(s).
\]
Summarizing, we get that
\[
\underline{\Phi_\rho}(t,s) \leq \Phi(t,s,u,v) \leq \overline{\Phi_\rho}(t,s),
\]
where
\[
\underline{\Phi_\rho}(t,s) := e^{-2\rho} [k_+(t,s)g_+(s)+k_-(t,s)g_-(s)] - e^{2\rho} [k_+(t,s)g_-(s)+k_-(t,s)g_+(s)]
\]
and
\[
\overline{\Phi_\rho}(t,s) := e^{2\rho} [k_+(t,s)g_+(s)+k_-(t,s)g_-(s)] - e^{-2\rho} [k_+(t,s)g_-(s)+k_-(t,s)g_+(s)].
\]
Both functions are continuous on $[0,1]^2$, being sums and products of continuous functions, and hence are integrable.

In summary, $(h_1)$--$(h_3)$ of Theorem~\ref{main_thm} are satisfied. We now need to check in which cases $(h_4)$ holds. To do so, we have to study the sign of the functions
\[
\underline{F_\rho}(t):=\int_0^1 \underline{\Phi_\rho}(t,s)\,ds \quad\text{and}\quad \overline{F_\rho}(t):=\int_0^1 \overline{\Phi_\rho}(t,s)\,ds.
\]
Before doing that, we have to study the sign of the function $k(t,s)g(s)$. First of all, $g$ is non-negative in the interval $[0,2/3]$ and non-positive in the interval $[2/3,1]$. On the other hand, the Green's function $k(t,s)$ also changes sign. For $x \in [0,1]$, we have
\[
\cos(\omega x) \geq 0 \quad\iff\quad \dfrac{10\pi}{9}x \leq \dfrac{\pi}{2} \quad\iff\quad x \leq \dfrac{9}{20}.
\]
Similarly, for $y \in [0,1]$,
\[
\cos(\omega-\omega y) \geq 0 \quad\iff\quad y \geq \dfrac{11}{20}.
\]

Recalling that
\[
k(t,s)=\frac{1}{\omega \sin(\omega)}
\begin{cases}
    \cos(\omega(1-s))\cos(\omega t), &0\leq t\leq s\leq1, \\
    \cos(\omega(1-t))\cos(\omega s), &0\leq s\leq t\leq1,
\end{cases}
\]
and noting that $\omega\sin(\omega)<0$, we obtain the following facts:\\
In the triangle $s \leq t$, it holds that
\[
k(t,s) \geq 0 \text{ in } \{(t,s) \in [0,11/20]\times[0,9/20] \mid s\leq t\} \cup \{(t,s) \in [11/20,1]\times[9/20,1] \mid s\leq t\}
\]
and
\[
k(t,s) \leq 0 \text{ in } \{(t,s) \in [9/20,11/20]\times[9/20,11/20] \mid s\leq t\} \cup \bigl([11/20,1]\times[0,9/20]\bigr).
\]
At the same time, in the triangle $t \leq s$, it holds that
\[
k(t,s) \geq 0 \text{ in } \{(t,s) \in [0,9/20]\times[0,11/20] \mid t\leq s\} \cup \{(t,s) \in [9/20,1]\times[11/20,1] \mid t\leq s\}
\]
and
\[
k(t,s) \leq 0 \text{ in } \bigl([0,9/20]\times[11/20,1]\bigr) \cup \{(t,s) \in [9/20,11/20]\times[9/20,11/20] \mid t\leq s\}.
\]
Figure~\ref{fig:Sign_of_k(t,s)} shows the sign of the function $k(t,s)$ on $[0,1]^2$.
\begin{figure}[H]
    \centering
    \includegraphics[width=0.7\linewidth]{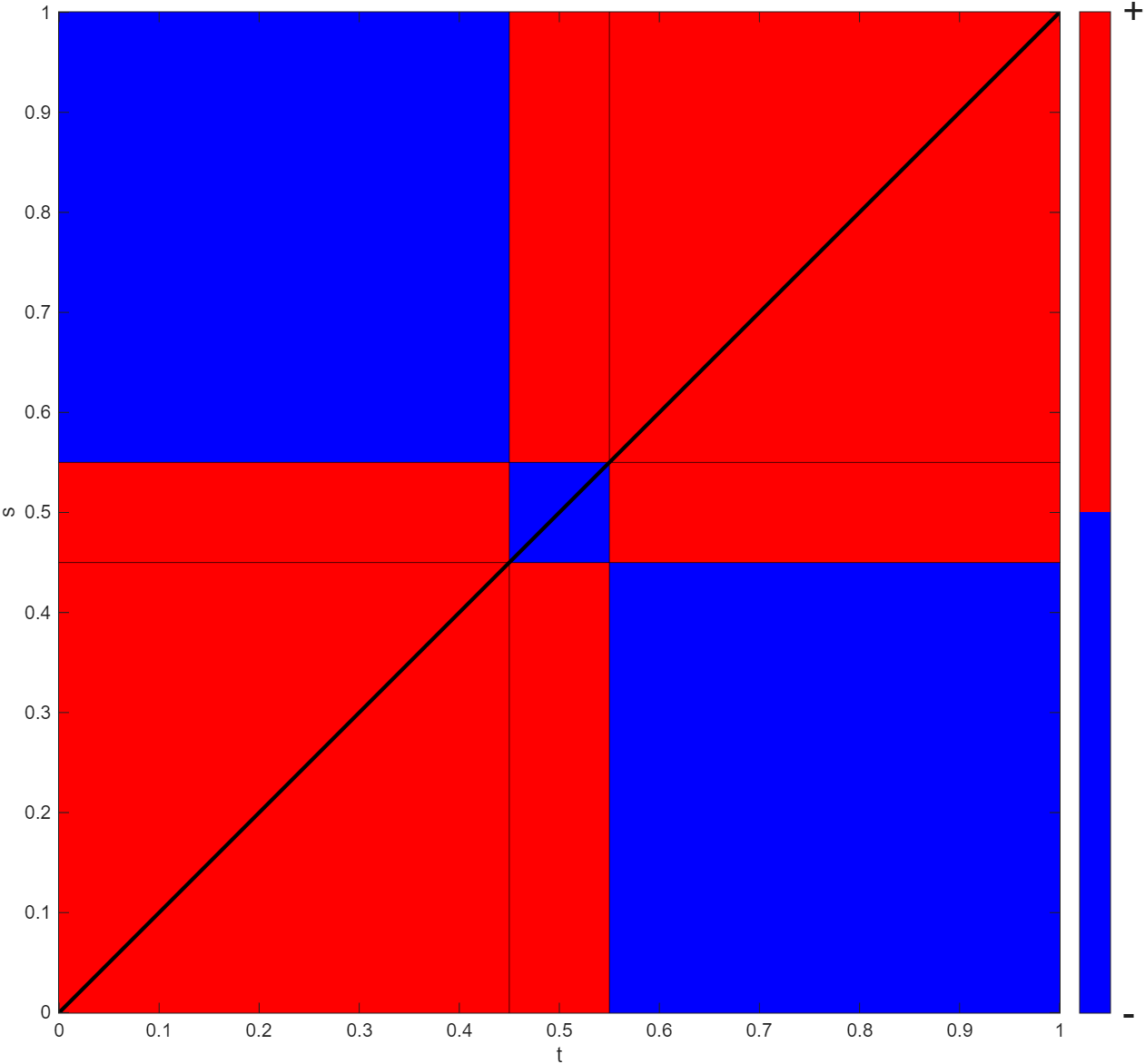}
    \caption{Sign of the Green's function $k(t,s)$.}
    \label{fig:Sign_of_k(t,s)}
\end{figure}

Now, we can put together the changes of sign of the functions $k(t,s)$ and $g(s)$ to get that:
\begin{itemize}
    \item $k(t,s)g(s)=k_+(t,s)g_+(s) \geq 0$ in
    \begin{align*}
        A_1 &= \{(t,s) \in [0,9/20]\times[0,11/20] \mid t\leq s\},\\
        A_2 &= \{(t,s) \in [9/20,1]\times[11/20,2/3] \mid t\leq s\},\\
        A_3 &= \{(t,s) \in [0,11/20]\times[0,9/20] \mid s\leq t\},\\
        A_4 &= \{(t,s) \in [11/20,1]\times[9/20,2/3] \mid s\leq t\}.
    \end{align*}
    
    \item $k(t,s)g(s)=k_-(t,s)g_-(s) \geq 0$ in
    \[
    A_5 = [0,9/20]\times[2/3,1].
    \]
    
    \item $k(t,s)g(s)=-k_+(t,s)g_-(s) \leq 0$ in
    \begin{align*}
        B_1 &= \{(t,s) \in [9/20,1]\times[2/3,1] \mid t\leq s\},\\
        B_2 &= \{(t,s) \in [11/20,1]\times[2/3,1] \mid s\leq t\}.
    \end{align*}
    
    \item $k(t,s)g(s)=-k_-(t,s)g_+(s) \leq 0$ in
    \begin{align*}
        B_3 &= [0,9/20]\times[11/20,2/3],\\
        B_4 &= \{(t,s) \in [9/20,11/20]\times[9/20,11/20] \mid t\leq s\},\\
        B_5 &= \{(t,s) \in [9/20,11/20]\times[9/20,11/20] \mid s\leq t\},\\
        B_6 &= [11/20,1]\times[0,9/20].
    \end{align*}
\end{itemize}
Figure~\ref{fig:Sign_of_k(t,s)g(s)} illustrates the sign of the function $k(t,s)g(s)$ on $[0,1]^2$.
\begin{figure}[H]
    \centering
    \includegraphics[width=0.7\linewidth]{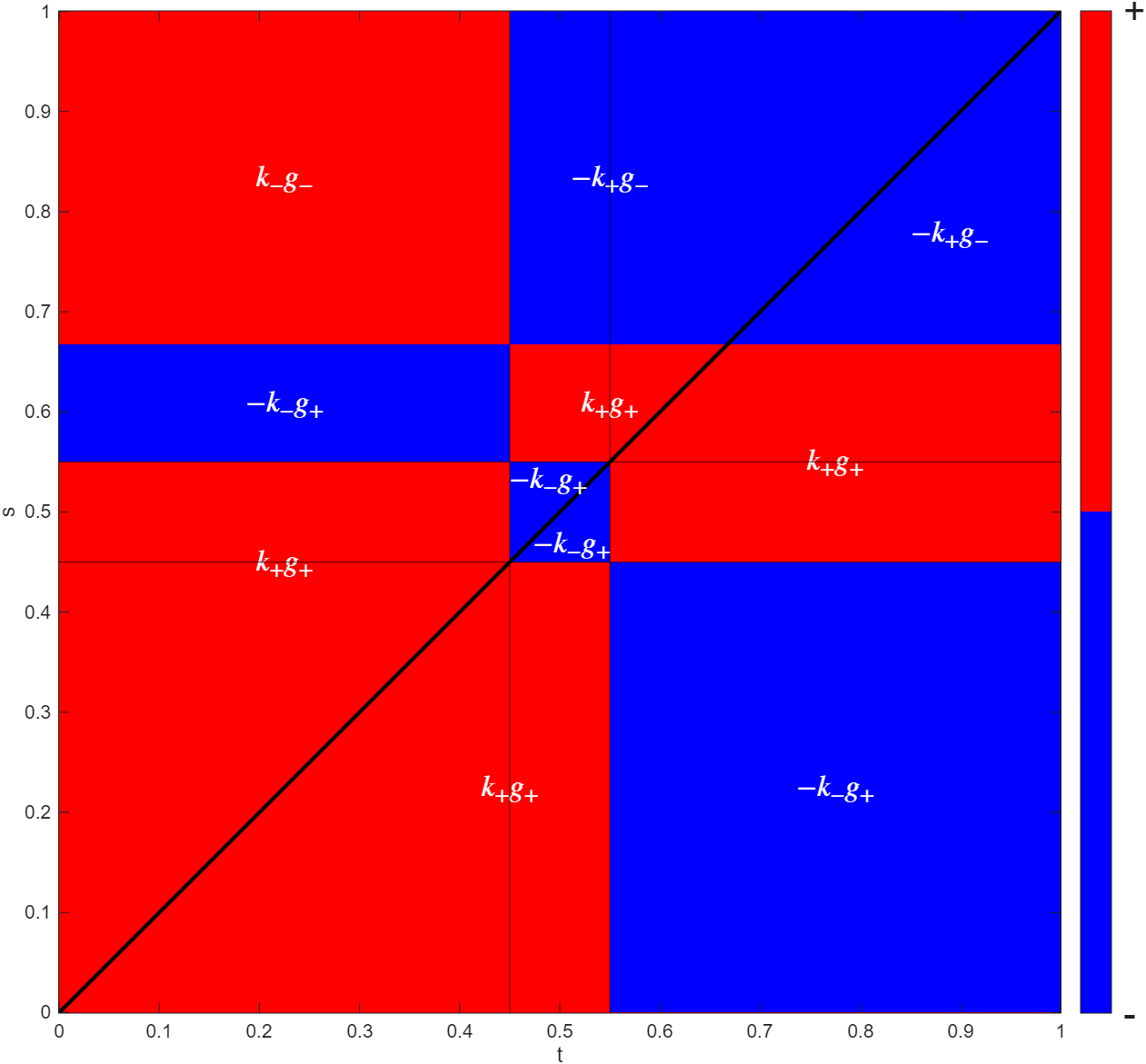}
    \caption{Sign of the function $k(t,s)g(s)$.}
    \label{fig:Sign_of_k(t,s)g(s)}
\end{figure}

Also, for every fixed $i\in\{1,\ldots,5\}$, $j\in\{1,\ldots,6\}$ and $t \in [0,1]$, we define the sets
\[
A_i(t)=\{s\in[0,1]:(t,s)\in A_i\},\qquad
B_j(t)=\{s\in[0,1]:(t,s)\in B_j\}.
\]
So far, we have that, for every $t \in [0,1]$,
\begin{align*}
    \underline{F_\rho}(t) =& \int_0^1 \underline{\Phi_\rho}(t,s) \,ds \\
    =&\ e^{-2\rho} \left[ \int_0^1 k_+(t,s)g_+(s) \, ds +\int_0^1 k_-(t,s)g_-(s) \, ds  \right] \\
    & - e^{2\rho} \left[ \int_0^1 k_+(t,s)g_-(s) \, ds +\int_0^1 k_-(t,s)g_+(s) \, ds \right]\\
    =& e^{-2\rho} \left[ \sum_{i=1}^4 \int_{A_i(t)} k(t,s)g(s) \, ds + \int_{A_5} k(t,s)g(s) \, ds  \right] \\
    & + e^{2\rho} \left[ \sum_{i=1}^2 \int_{B_i(t)} k(t,s)g(s) \, ds +\sum_{i=3}^6 \int_{B_i(t)} k(t,s)g(s) \, ds \right]
\end{align*}
and
\begin{align*}
    \overline{F_\rho}(t) =& \int_0^1 \overline{\Phi_\rho}(t,s) \,ds \\
    =&\ e^{2\rho} \left[ \int_0^1 k_+(t,s)g_+(s) \, ds +\int_0^1 k_-(t,s)g_-(s) \, ds  \right] \\
    & - e^{-2\rho} \left[ \int_0^1 k_+(t,s)g_-(s) \, ds +\int_0^1 k_-(t,s)g_+(s) \, ds \right]\\
    =& e^{2\rho} \left[ \sum_{i=1}^4 \int_{A_i(t)} k(t,s)g(s) \, ds + \int_{A_5(t)} k(t,s)g(s) \, ds  \right] \\
    & + e^{-2\rho} \left[ \sum_{j=1}^2 \int_{B_j(t)} k(t,s)g(s) \, ds +\sum_{j=3}^6 \int_{B_j(t)} k(t,s)g(s) \, ds \right].
\end{align*}

The next step is to compute, for $i=1,\ldots,5$ and $j=1,\ldots,6$, all the integral functions
\[
f_{A_i}(t) = \int_{A_i(t)} k(t,s)g(s) \, ds, \quad f_{B_j}(t) = \int_{B_j(t)} k(t,s)g(s) \, ds.
\]
To do so, we set $q=1/(\omega\sin(\omega))$ and use the primitives
\[
\int \cos(\omega-\omega s)\sin(bs) \,ds = \dfrac{\cos\left(\left(\omega -b\right)\,s-\omega \right)}{2\,\omega -2\,b}-\dfrac{\cos\left(\left(\omega +b\right)\,s-\omega \right)}{2\,\omega +2\,b}+C,
\]
and
\[
\int \cos(\omega s)\sin(bs)\,ds = \dfrac{\cos\left(\left(\omega -b\right)\,s\right)}{2\,\omega -2\,b}-\dfrac{\cos\left(\left(\omega +b\right)\,s\right)}{2\,\omega +2\,b}+C,
\]
and the fact that $9\omega/20=\pi/2$.

We start with the non-negative functions $f_{A_i}$. First of all, we have that
\[
f_{A_1}(t)=
\begin{cases}
    q\cos(\omega t) \displaystyle\int_t^{11/20} \cos(\omega-\omega s) \sin(bs)\,ds, &\text{if } t \in [0,9/20],\\
    0,&\text{otherwise}.
\end{cases}
\]
For $t \leq 9/20$:
\begin{align*}
    f_{A_1}(t) &= q\cos(\omega t)\int_t^{11/20} \cos(\omega-\omega s) \sin(bs)\,ds \\
    &= q\cos(\omega t) \left[ \frac{\cos\left((\omega -b)s-\omega \right)}{2\omega -2b}-\frac{\cos\left((\omega +b)s-\omega \right)}{2\omega +2b} \right]_t^{11/20} \\
    &= q\cos(\omega t) \left[ \frac{\cos\left(-\frac{9\omega}{20}-\frac{11b}{20}\right)}{2\omega -2b}-\frac{\cos\left(-\frac{9\omega}{20}+\frac{11b}{20}\right)}{2\omega +2b} - \frac{\cos\left((\omega -b)t-\omega \right)}{2\omega -2b}+\frac{\cos\left((\omega +b)t-\omega \right)}{2\omega +2b} \right] \\
    &= \frac{q\cos(\omega t)}{2(\omega^2-b^2)} \left[ (\omega+b)\cos\left(\frac{\pi}{2}+\frac{11b}{20}\right) - (\omega-b)\cos\left(\frac{\pi}{2}-\frac{11b}{20}\right) \right.\\
    &\qquad\qquad\qquad \left. - (\omega+b)\cos\left((\omega-b)t-\omega\right) + (\omega-b)\cos\left((\omega+b)t-\omega\right) \right] \\
    &= \frac{q\cos(\omega t)}{2(\omega^2-b^2)} \left[ -(\omega+b)\sin\left(\frac{11b}{20}\right) - (\omega-b)\sin\left(\frac{11b}{20}\right) \right.\\
    &\qquad\qquad\qquad \left. - (\omega+b)\cos\left((\omega-b)t-\omega\right) + (\omega-b)\cos\left((\omega+b)t-\omega\right) \right] \\
    &= \frac{q\cos(\omega t)}{2(\omega^2-b^2)} \left[ -2\omega\sin\left(\frac{11b}{20}\right) - (\omega+b)\cos\left((\omega-b)t-\omega\right) + (\omega-b)\cos\left((\omega+b)t-\omega\right) \right].
\end{align*}

We now continue with $f_{A_2}$:
\[
f_{A_2}(t)=
\begin{cases}
    q \cos(\omega t) \displaystyle\int_{11/20}^{2/3} \cos(\omega-\omega s) \sin(bs)\,ds, & \text{if } t \in [9/20,11/20],\\
    q \cos(\omega t) \displaystyle\int_t^{2/3} \cos(\omega-\omega s) \sin(bs)\,ds, & \text{if } t \in (11/20,2/3],\\
    0, & \text{otherwise}.
\end{cases}
\]
For $t \in (11/20, 2/3]$, we get that:
\begin{align*}
    f_{A_2}(t) &= q\cos(\omega t)\int_t^{2/3} \cos(\omega-\omega s) \sin(bs)\,ds \\
    &= q\cos(\omega t) \left[ \frac{\cos\left((\omega -b)s-\omega \right)}{2\omega -2b}-\frac{\cos\left((\omega +b)s-\omega \right)}{2\omega +2b} \right]_t^{2/3} \\
    &= \frac{q\cos(\omega t)}{2(\omega^2-b^2)} \left[ (\omega+b)\cos\left((\omega-b)\tfrac{2}{3}-\omega\right) - (\omega-b)\cos\left((\omega+b)\tfrac{2}{3}-\omega\right) \right.\\
    &\qquad\qquad\qquad \left. - (\omega+b)\cos\left((\omega-b)t-\omega\right) + (\omega-b)\cos\left((\omega+b)t-\omega\right) \right]\\
    &= \frac{q\cos(\omega t)}{2(\omega^2-b^2)} \left[ -(\omega+b)\cos\left(\frac{\omega}{3}\right) + (\omega-b)\cos\left(\frac{\omega}{3}\right) \right.\\
    &\qquad\qquad\qquad \left. - (\omega+b)\cos\left((\omega-b)t-\omega\right) + (\omega-b)\cos\left((\omega+b)t-\omega\right) \right] \\
    &= \frac{q\cos(\omega t)}{2(\omega^2-b^2)} \left[ -2b\cos\left(\frac{\omega}{3}\right) - (\omega+b)\cos\left((\omega-b)t-\omega\right) + (\omega-b)\cos\left((\omega+b)t-\omega\right) \right].
\end{align*}
For $t \in [9/20, 11/20]$, the lower integration bound is frozen at $s = 11/20$. Therefore:
\begin{align*}
    f_{A_2}(t) &= \frac{q\cos(\omega t)}{2(\omega^2-b^2)} \left[ -2b\cos\left(\frac{\omega}{3}\right) + (\omega+b)\sin\left(\frac{11b}{20}\right) + (\omega-b)\sin\left(\frac{11b}{20}\right) \right] \\
    &= \frac{q\cos(\omega t)}{2(\omega^2-b^2)} \left[ 2\omega\sin\left(\frac{11b}{20}\right) - 2b\cos\left(\frac{\omega}{3}\right) \right].
\end{align*}

At the same time, we have that
\[
f_{A_3}(t)=
\begin{cases}
    q \cos(\omega-\omega t) \displaystyle\int_0^t \cos(\omega s) \sin(bs)\,ds, & \text{if } t \in [0,9/20),\\
    q \cos(\omega-\omega t) \displaystyle\int_0^{9/20} \cos(\omega s) \sin(bs)\,ds, & \text{if } t \in [9/20,11/20],\\
    0, & \text{otherwise}.
\end{cases}
\]
For every $t \in [0,9/20)$:
\begin{align*}
    f_{A_3}(t) &= q\cos(\omega(1-t))\int_0^{t} \cos(\omega s) \sin(bs)\,ds \\
    &= q\cos(\omega(1-t)) \left[ \frac{\cos\left((\omega -b)s \right)}{2\omega-2b}-\frac{\cos\left((\omega +b)s\right)}{2\omega +2b} \right]_0^{t} \\
    &= \frac{q\cos(\omega(1-t))}{2(\omega^2-b^2)} \left[ (\omega+b)\cos\left((\omega-b)t\right) - (\omega-b)\cos\left((\omega+b)t\right) - (\omega+b) + (\omega-b) \right] \\
    &= \frac{q\cos(\omega(1-t))}{2(\omega^2-b^2)} \left[ (\omega+b)\cos\left((\omega-b)t\right) - (\omega-b)\cos\left((\omega+b)t\right) - 2b \right].
\end{align*}
For $t \in [9/20, 11/20]$, the upper integration bound is frozen at $s = 9/20$; hence we get that, since
\[
(\omega \pm b)\frac{9}{20} = \frac{\pi}{2} \pm \frac{9b}{20},
\]
\begin{align*}
    f_{A_3}(t) &= \frac{q\cos(\omega(1-t))}{2(\omega^2-b^2)} \left[ (\omega+b)\sin\left(\frac{9b}{20}\right) + (\omega-b)\sin\left(\frac{9b}{20}\right) - 2b \right] \\
    &= \frac{q\cos(\omega(1-t))}{2(\omega^2-b^2)} \left[ 2\omega\sin\left(\frac{9b}{20}\right) - 2b \right].
\end{align*}
Also, we have that
\[
f_{A_4}(t)=
\begin{cases}
    q \cos(\omega-\omega t) \displaystyle\int_{9/20}^t \cos(\omega s) \sin(bs)\,ds, & \text{if } t \in [11/20,2/3],\\
    q \cos(\omega-\omega t) \displaystyle\int_{9/20}^{2/3} \cos(\omega s) \sin(bs)\,ds, & \text{if } t \in (2/3,1],\\
    0, & \text{otherwise}.
\end{cases}
\]
For $t \in [11/20,2/3]$, we obtain that
\begin{align*}
    f_{A_4}(t) &= q\cos(\omega(1-t))\int_{9/20}^{t} \cos(\omega s) \sin(bs)\,ds \\
    &= q\cos(\omega(1-t)) \left[ \frac{\cos\left((\omega -b)s \right)}{2\omega-2b}-\frac{\cos\left((\omega +b)s\right)}{2\omega +2b} \right]_{9/20}^{t} \\
    &= \frac{q\cos(\omega(1-t))}{2(\omega^2-b^2)} \left[ (\omega+b)\cos\left((\omega-b)t\right) - (\omega-b)\cos\left((\omega+b)t\right) \right. \\
    &\qquad\qquad\qquad\qquad \left. - (\omega+b)\cos\left((\omega-b)\tfrac{9}{20}\right) + (\omega-b)\cos\left((\omega+b)\tfrac{9}{20}\right) \right] \\
    &= \frac{q\cos(\omega(1-t))}{2(\omega^2-b^2)} \left[ (\omega+b)\cos\left((\omega-b)t\right) - (\omega-b)\cos\left((\omega+b)t\right) \right. \\
    &\qquad\qquad\qquad\qquad \left. - (\omega+b)\sin\left(\frac{9b}{20}\right) - (\omega-b)\sin\left(\frac{9b}{20}\right) \right] \\
    &= \frac{q\cos(\omega(1-t))}{2(\omega^2-b^2)} \left[ (\omega+b)\cos\left((\omega-b)t\right) - (\omega-b)\cos\left((\omega+b)t\right) - 2\omega\sin\left(\frac{9b}{20}\right) \right].
\end{align*}
For $t \in (2/3, 1]$, the upper integration bound is frozen at $s = 2/3$; hence we obtain that
\begin{align*}
    f_{A_4}(t) &= \frac{q\cos(\omega(1-t))}{2(\omega^2-b^2)} \left[ -(\omega+b)\cos\left(\frac{2\omega}{3}\right) + (\omega-b)\cos\left(\frac{2\omega}{3}\right) - 2\omega\sin\left(\frac{9b}{20}\right) \right] \\
    &= \frac{q\cos(\omega(1-t))}{2(\omega^2-b^2)} \left[ -2b\cos\left(\frac{2\omega}{3}\right) - 2\omega\sin\left(\frac{9b}{20}\right) \right].
\end{align*}
Finally,
\[
f_{A_5}(t)=
\begin{cases}
    q\cos(\omega t)\displaystyle\int_{2/3}^{1} \cos(\omega(1-s))\sin(bs)\,ds,& t \in [0,9/20],\\
    0,&\text{otherwise}.
\end{cases}
\]
In particular, for every $t \leq 9/20$:
\begin{align*}
    f_{A_5}(t) &= q\cos(\omega t)\int_{2/3}^{1} \cos(\omega(1-s))\sin(bs)\,ds \\
    &= \frac{q\cos(\omega t)}{2(\omega^2-b^2)}\left[(\omega+b)\cos\left(\frac{\omega}{3}\right) - (\omega-b)\cos\left(\frac{\omega}{3}\right)\right] \\
    &= \frac{qb\cos(\omega t)\cos\left(\frac{\omega}{3}\right)}{\omega^2-b^2}.
\end{align*}
Note that these five piecewise functions are continuous on $[0,1]$.

In summary, these are the analytic expressions of the five integral functions $f_{A_1},\ldots,f_{A_5}$:
\[
f_{A_1}(t)=
\begin{cases}
    \frac{q\cos(\omega t)}{2(\omega^2-b^2)} \left[ -2\omega\sin\left(\frac{11b}{20}\right) - (\omega+b)\cos\left((\omega-b)t-\omega\right) \right.\\
    \qquad\left. + (\omega-b)\cos\left((\omega+b)t-\omega\right) \right], & t \in [0,9/20),\\
    0,&\text{otherwise},
\end{cases}
\]
\[
f_{A_2}(t)=
\begin{cases}
    \frac{q\cos(\omega t)}{2(\omega^2-b^2)} \left[ 2\omega\sin\left(\frac{11b}{20}\right) - 2b\cos\left(\frac{\omega}{3}\right) \right], &t \in (9/20,11/20],\\
    \frac{q\cos(\omega t)}{2(\omega^2-b^2)} \left[ -2b\cos\left(\frac{\omega}{3}\right) - (\omega+b)\cos\left((\omega-b)t-\omega\right) \right.\\
    \qquad\left.+ (\omega-b)\cos\left((\omega+b)t-\omega\right) \right], &t \in (11/20,2/3),\\
    0, & \text{otherwise},
\end{cases}
\]
\[
f_{A_3}(t)=
\begin{cases}
    \frac{q\cos(\omega(1-t))}{2(\omega^2-b^2)} \left[ (\omega+b)\cos\left((\omega-b)t\right) - (\omega-b)\cos\left((\omega+b)t\right) - 2b \right], & t \in [0,9/20),\\
    \frac{q\cos(\omega(1-t))}{2(\omega^2-b^2)} \left[ 2\omega\sin\left(\frac{9b}{20}\right) - 2b \right], & t \in [9/20,11/20),\\
    0, & \text{otherwise},
\end{cases}
\]
\[
f_{A_4}(t)=
\begin{cases}
    \frac{q\cos(\omega(1-t))}{2(\omega^2-b^2)} \left[ (\omega+b)\cos\left((\omega-b)t\right) \right.\\
    \qquad\left.- (\omega-b)\cos\left((\omega+b)t\right) - 2\omega\sin\left(\frac{9b}{20}\right) \right], & t \in (11/20,2/3),\\
    \frac{q\cos(\omega(1-t))}{2(\omega^2-b^2)} \left[ -2b\cos\left(\frac{2\omega}{3}\right) - 2\omega\sin\left(\frac{9b}{20}\right) \right], & t \in [2/3,1],\\
    0, & \text{otherwise},
\end{cases}
\]
\[
f_{A_5}(t) =
\begin{cases}
    \frac{qb\cos(\omega t)\cos\left(\frac{\omega}{3}\right)}{\omega^2-b^2}, &t \in [0,9/20],\\
    0,&\text{otherwise}.
\end{cases}\]

We now compute the non-positive functions $f_{B_j}(t)$. As before, we use the two primitives
\[
p_1(s) = \frac{\cos\left((\omega-b)s-\omega\right)}{2(\omega-b)} - \frac{\cos\left((\omega+b)s-\omega\right)}{2(\omega+b)}, \qquad p_2(s) = \frac{\cos\left((\omega-b)s\right)}{2(\omega-b)} - \frac{\cos\left((\omega+b)s\right)}{2(\omega+b)},
\]
and the facts that $9\omega/20 = \pi/2$ and $2b/3 = \pi$.

Let us start with $f_{B_1}$:
\[
f_{B_1}(t) = \begin{cases}
    q\cos(\omega t)\displaystyle\int_{2/3}^{1}\cos(\omega(1-s))\sin(bs)\,ds, & t \in [9/20, 2/3], \\
    q\cos(\omega t)\displaystyle\int_t^{1}\cos(\omega(1-s))\sin(bs)\,ds, & t \in (2/3, 1], \\
    0, & \text{otherwise.}
\end{cases}
\]
For every $t \in (2/3, 1]$ we obtain that
\begin{align*}
    f_{B_1}(t) &= q\cos(\omega t)\int_t^1 \cos(\omega(1-s))\sin(bs)\,ds \\
    &= q\cos(\omega t)\left[p_1(1) - p_1(t)\right] \\
    &= q\cos(\omega t) \left[-\frac{\cos\left((\omega-b)t-\omega\right)}{2(\omega-b)} + \frac{\cos\left((\omega+b)t-\omega\right)}{2(\omega+b)}\right] \\
    &= \frac{q\cos(\omega t)}{2(\omega^2-b^2)}\left[-(\omega+b)\cos\left((\omega-b)t-\omega\right) + (\omega-b)\cos\left((\omega+b)t-\omega\right)\right].
\end{align*}
For $t \in [9/20, 2/3]$, the lower integration bound is frozen at $s = 2/3$, so that, for every $t \in [9/20, 2/3]$:
\[
f_{B_1}(t) = q\cos(\omega t)\left[p_1(1) - p_1(2/3)\right] = \frac{qb\cos(\omega t)\cos\left(\frac{\omega}{3}\right)}{\omega^2-b^2}.
\]
Now, we have that
\[
f_{B_2}(t) = \begin{cases}
    q\cos(\omega(1-t))\displaystyle\int_{2/3}^t \cos(\omega s)\sin(bs)\,ds, & t \in [2/3,1], \\
    0, & \text{otherwise.}
\end{cases}
\]
For $t \in [2/3, 1]$:
\begin{align*}
    f_{B_2}(t) &= q\cos(\omega(1-t))\int_{2/3}^t \cos(\omega s)\sin(bs)\,ds \\
    &= q\cos(\omega(1-t))\left[p_2(t) - p_2(2/3)\right] \\
    &= q\cos(\omega(1-t))\left[\frac{\cos\left((\omega-b)t\right)}{2(\omega-b)} - \frac{\cos\left((\omega+b)t\right)}{2(\omega+b)} + \frac{b\cos\left(\frac{2\omega}{3}\right)}{\omega^2-b^2}\right] \\
    &= \frac{q\cos(\omega(1-t))}{2(\omega^2-b^2)}\left[(\omega+b)\cos\left((\omega-b)t\right) - (\omega-b)\cos\left((\omega+b)t\right) + 2b\cos\left(\frac{2\omega}{3}\right)\right].
\end{align*}
We now find the analytical expression of
\[
f_{B_3}(t) = \begin{cases}
    q\cos(\omega t)\displaystyle\int_{11/20}^{2/3} \cos(\omega-\omega s)\sin(bs)\,ds, & t \in [0,9/20], \\
    0, & \text{otherwise.}
\end{cases}
\]
In detail, for every $t \in [0,9/20]$, the function reads as follows:
\begin{align*}
    f_{B_3}(t) &= q\cos(\omega t)\int_{11/20}^{2/3}\cos(\omega(1-s))\sin(bs)\,ds \\
    &= q\cos(\omega t)\left[p_1(2/3) - p_1(11/20)\right] \\
    &= q\cos(\omega t)\left[\frac{-b\cos(\omega/3)}{\omega^2-b^2} + \frac{\sin(11b/20)}{2(\omega-b)} + \frac{\sin(11b/20)}{2(\omega+b)}\right]\\
    &= q\cos(\omega t)\left[\frac{-b\cos(\omega/3)}{\omega^2-b^2} + \frac{\omega\sin\left(\frac{11b}{20}\right)}{\omega^2-b^2}\right]\\
    &= \frac{q\cos(\omega t)}{\omega^2-b^2}\left[\omega\sin\left(\frac{11b}{20}\right) - b\cos\left(\frac{\omega}{3}\right)\right].
\end{align*}
At the same time:
\[
f_{B_4}(t)=
\begin{cases}
    q\cos(\omega t)\displaystyle\int_t^{11/20}\cos(\omega(1-s))\sin(bs)\,ds, & t \in [9/20,11/20],\\
    0,&\text{otherwise}.
\end{cases}
\]
For $t \in [9/20,11/20]$, note that the function has the same expression as the function $f_{A_1}$ on $[0,9/20]$. Therefore, for every $t \in [9/20,11/20]$:
\begin{align*}
    f_{B_4}(t) &= q\cos(\omega t)\int_t^{11/20}\cos(\omega(1-s))\sin(bs)\,ds \\
    &= \frac{q\cos(\omega t)}{2(\omega^2-b^2)}\left[-2\omega\sin\left(\frac{11b}{20}\right) - (\omega+b)\cos\left((\omega-b)t-\omega\right) + (\omega-b)\cos\left((\omega+b)t-\omega\right)\right].
\end{align*}
Let us continue with $f_{B_5}$:
\[
f_{B_5}(t)=
\begin{cases}
    q\cos(\omega(1-t))\displaystyle\int_{9/20}^t\cos(\omega s)\sin(bs)\,ds, & t \in [9/20,11/20],\\
    0,&\text{otherwise}.
\end{cases}
\]
Similarly to before, the integral that appears here coincides with the one computed for $f_{A_4}$ on $[11/20,2/3]$. Therefore, for every $t \in [9/20,11/20]$, we have that
\begin{align*}
    f_{B_5}(t) &= q\cos(\omega(1-t))\int_{9/20}^t\cos(\omega s)\sin(bs)\,ds \\
    &= \frac{q\cos(\omega(1-t))}{2(\omega^2-b^2)}\left[(\omega+b)\cos\left((\omega-b)t\right) - (\omega-b)\cos\left((\omega+b)t\right) - 2\omega\sin\left(\frac{9b}{20}\right)\right].
\end{align*}
Finally, we have that
\[
f_{B_6}(t)=
\begin{cases}
    q\cos(\omega(1-t))\displaystyle\int_0^{9/20}\cos(\omega s)\sin(bs)\,ds, & t \in [11/20,1],\\
    0,&\text{otherwise}.
\end{cases}
\]
For $t \in [11/20, 1]$:
\begin{align*}
    f_{B_6}(t) &= q\cos(\omega(1-t))\int_0^{9/20}\cos(\omega s)\sin(bs)\,ds \\
    &= q\cos(\omega(1-t))\left[p_2(9/20) - p_2(0)\right]\\
    &= q\cos(\omega(1-t))\frac{\omega\sin(9b/20) - b}{\omega^2-b^2} \\
    &= \frac{q\cos(\omega(1-t))}{2(\omega^2-b^2)}\left[2\omega\sin\left(\frac{9b}{20}\right) - 2b\right].
\end{align*}

As in the case of the $f_{A_i}$, all the six functions $f_{B_j}$ are continuous on $[0,1]$. These are their analytic expressions:
\[
f_{B_1}(t) =
\begin{cases}
    \frac{qb\cos(\omega t)\cos\left(\frac{\omega}{3}\right)}{(\omega^2-b^2)}, & t \in [9/20,2/3),\\
    \frac{q\cos(\omega t)}{2(\omega^2-b^2)}\left[-(\omega+b)\cos\left((\omega-b)t-\omega\right)+(\omega-b)\cos\left((\omega+b)t-\omega\right)\right],& t \in [2/3,1],\\
    0, & \text{otherwise,}
\end{cases}
\]
\[
f_{B_2}(t)=
\begin{cases}
    \frac{q\cos(\omega(1-t))}{2(\omega^2-b^2)}\left[(\omega+b)\cos\left((\omega-b)t\right)-(\omega-b)\cos\left((\omega+b)t\right)+2b\cos\left(\frac{2\omega}{3}\right)\right], & t \in [2/3,1],\\
    0, & \text{otherwise,}
\end{cases}
\]
\[
f_{B_3}(t) =
\begin{cases}
    \frac{q\cos(\omega t)}{\omega^2-b^2}\left[\omega\sin\left(\frac{11b}{20}\right)-b\cos\left(\frac{\omega}{3}\right)\right], & t \in [0,9/20],\\
    0, & \text{otherwise,}
\end{cases}
\]
\[
f_{B_4}(t) =
\begin{cases}
    \frac{q\cos(\omega t)}{2(\omega^2-b^2)}\left[-2\omega\sin\left(\frac{11b}{20}\right)-(\omega+b)\cos\left((\omega-b)t-\omega\right)\right.\\
    \qquad\left.+(\omega-b)\cos\left((\omega+b)t-\omega\right)\right], & t \in [9/20,11/20],\\
    0, & \text{otherwise,}
\end{cases}
\]
\[
f_{B_5}(t) =
\begin{cases}
    \frac{q\cos(\omega(1-t))}{2(\omega^2-b^2)}\left[(\omega+b)\cos\left((\omega-b)t\right)-(\omega-b)\cos\left((\omega+b)t\right)-2\omega\sin\left(\frac{9b}{20}\right)\right],\\
    \hfill t \in [9/20,11/20],\\
    0, \hfill \text{otherwise,}
\end{cases}
\]
\[
f_{B_6}(t) =
\begin{cases}
    \frac{q\cos(\omega(1-t))}{2(\omega^2-b^2)}\left[2\omega\sin\left(\frac{9b}{20}\right)-2b\right], & t \in [11/20,1],\\
    0, & \text{otherwise.}
\end{cases}
\]

Until now, we have obtained the analytical expressions of the two functions
\[
P(\cdot) := \int_0^1 k_+(\cdot,s)g_+(s)\,ds + \int_0^1 k_-(\cdot,s)g_-(s)\,ds = \sum_{i=1}^5 f_{A_i}(\cdot)
\]
and 
\[
N(\cdot) := -\left( \int_0^1 k_+(\cdot,s)g_-(s)\,ds + \int_0^1 k_-(\cdot,s)g_+(s)\,ds \right) = \sum_{i=1}^6 f_{B_i}(\cdot).
\]

In other words, we know the analytical expressions of the parametric functions
\[
\underline{F_\rho}(t) = e^{-2\rho} P(t) + e^{2\rho} N(t), \qquad \overline{F_\rho}(t) = e^{2\rho} P(t) + e^{-2\rho} N(t).
\]
Figure~\ref{fig:P_and_N} shows the graphs of the functions $P(t)$ and $N(t)$, while Figure~\ref{fig:Flow_and_Fupp} illustrates the graphs of $\underline{F_\rho}$ and $\overline{F_\rho}$ for different values of the parameter $\rho$.
\begin{figure}[H]
    \centering
    \includegraphics[width=1\linewidth]{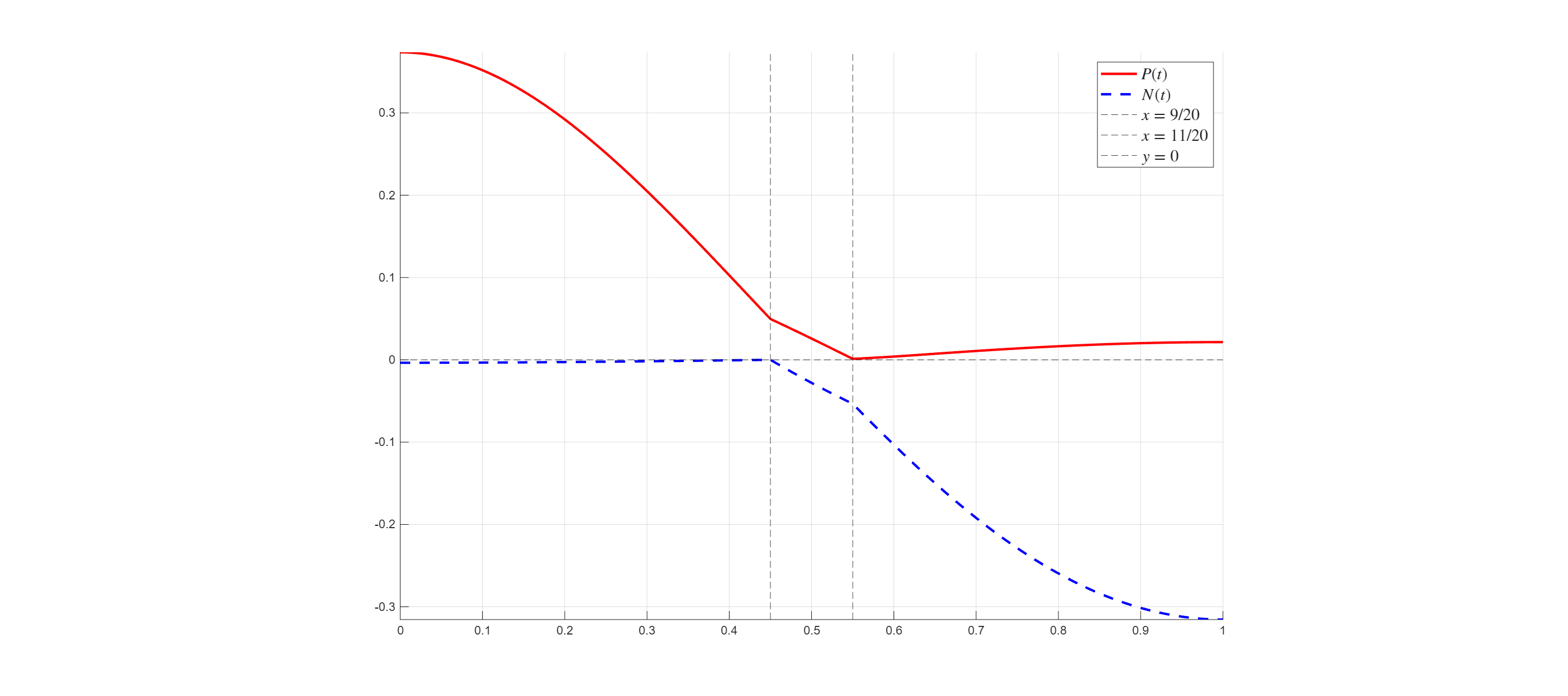}
    \caption{Plot of the functions $P(t)$ and $N(t)$.}
    \label{fig:P_and_N}
\end{figure}
\begin{figure}[H]
    \centering
    \includegraphics[width=1\linewidth]{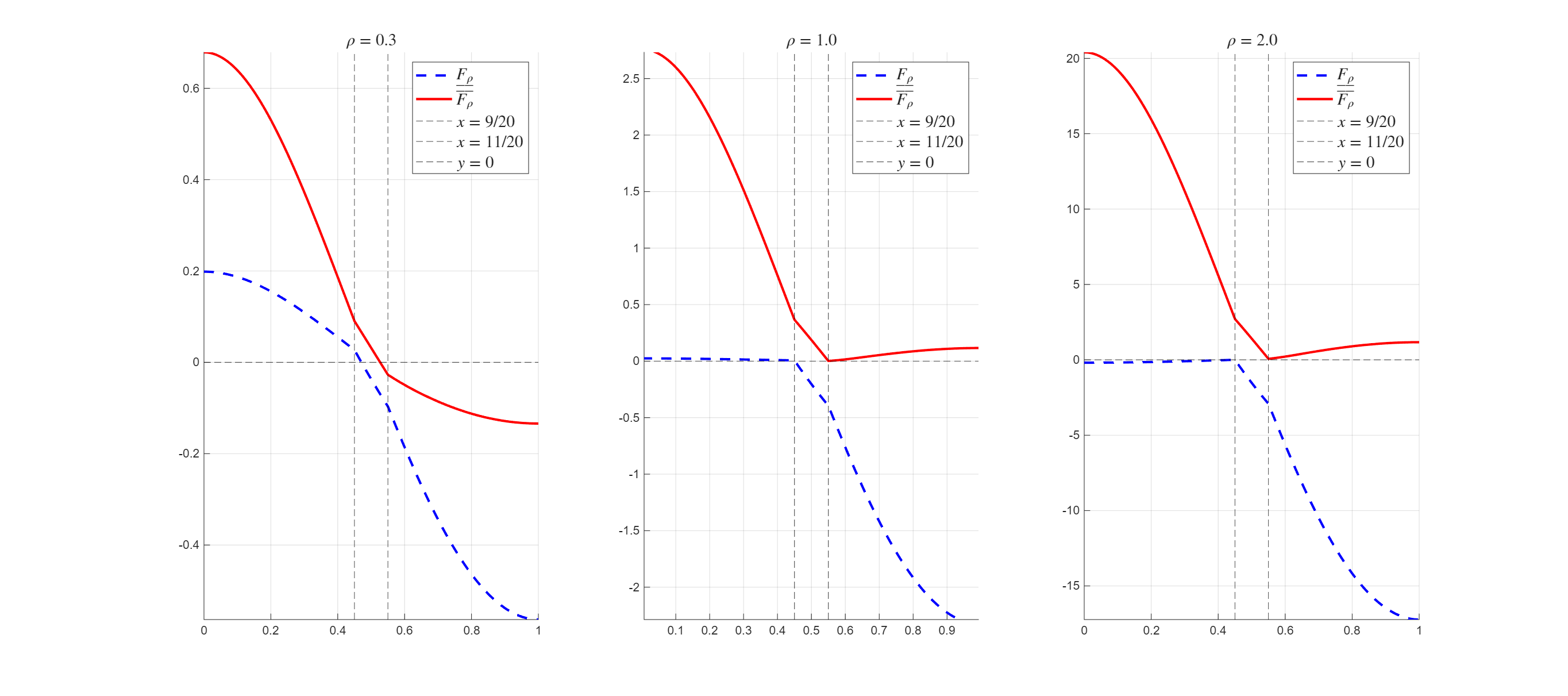}
    \caption{Plot of the functions $\underline{F_\rho}$ and $\overline{F_\rho}$ in the cases $\rho=0.3$, $\rho=1$, $\rho=2$.}
    \label{fig:Flow_and_Fupp}
\end{figure}
At this point, we may see if $P$ and $N$ are never zero. Let us start with $P$:
\begin{itemize}
    \item For $t \in [0,9/20)$, we have that
    \[
    P(t) \geq f_{A_5}(t) = \dfrac{qb\cos\left(\dfrac{\omega}{3}\right)}{\omega^2-b^2}\cos(\omega t) > 0.
    \]
    
    \item For $t \in [9/20,11/20)$, we get that
    \[
    P(t) \geq f_{A_3}(t) = \dfrac{q\cos(\omega(1-t))}{2(\omega^2-b^2)} \left[ 2\omega\sin\left(\dfrac{9b}{20}\right) - 2b \right] > 0.
    \]
    
    \item Setting $t=11/20$ yields
    \[
    P(t) = f_{A_2}(t) = \frac{q\cos\left(\frac{11}{18}\pi\right)}{2(\omega^2-b^2)} \left[ 2\omega\sin\left(\frac{11b}{20}\right) - 2b\cos\left(\frac{\omega}{3}\right) \right] > 0. 
    \]
    
    \item For $t \in (11/20, 2/3)$, we obtain that
    \[
    P(t) \geq f_{A_4}(t) = \frac{q\cos(\omega(1-t))}{2(\omega^2-b^2)} \cdot Z(t),
    \]
    where
    \begin{align*}
        Z(t) &:= (\omega+b)\cos\left((\omega-b)t\right) - (\omega-b)\cos\left((\omega+b)t\right) - 2\omega\sin\left(\frac{9b}{20}\right).
    \end{align*}
    First of all, $\frac{q}{2(\omega^2-b^2)} > 0$ and $\cos(\omega(1-t))>0$. Moreover, 
    \begin{align*}
        Z'(t) &= -(\omega+b)(\omega-b)\sin((\omega-b)t)+(\omega-b)(\omega+b)\sin((\omega+b)t) \\
        &= (\omega^2-b^2)[\sin((\omega+b)t)-\sin((\omega-b)t)] \\
        &= 2(\omega^2-b^2)\cos(\omega t)\sin(bt) > 0.
    \end{align*}
    Therefore,
    \[
    Z(t) \geq \inf_{t \in (11/20,2/3)} Z(t) = Z(11/20) \approx 0.22 > 0.
    \]
    Thus, we conclude that $P$ is strictly positive in $(11/20,2/3)$.
    
    \item For $t \in [2/3,1]$, we obtain that
    \[
    P(t) \geq f_{A_4}(t) = \frac{q\cos(\omega(1-t))}{2(\omega^2-b^2)} \left[ -2b\cos\left(\frac{2\omega}{3}\right) - 2\omega\sin\left(\frac{9b}{20}\right) \right] > 0.
    \]
\end{itemize}
Summarizing, $P(t)>0$ for every $t \in [0,1]$.

Now we proceed with $N$:
\begin{itemize}
    \item For $t \in [0, 9/20)$, we have that
    \[
    N(t) \leq f_{B_3}(t) = \frac{q\cos(\omega t)}{\omega^2-b^2}\left[\omega\sin\left(\frac{11b}{20}\right) - b\cos\left(\frac{\omega}{3}\right)\right] < 0.
    \]
    
    \item Setting $t = 9/20$ yields $N(t)=0$, so we may check if $t=9/20$ is the only zero of $N$.
    
    \item For $t \in (9/20, 2/3)$, we get that
    \[
    N(t) \leq f_{B_1}(t) = \frac{qb\cos(\omega t)\cos(\omega/3)}{\omega^2-b^2} < 0.
    \]
    
    \item For $t \in [2/3,1]$, we obtain that
    \[
    N(t) \leq f_{B_6}(t) = \frac{q\cos(\omega(1-t))}{2(\omega^2-b^2)}\left[2\omega\sin\left(\frac{9b}{20}\right) - 2b\right] < 0.
    \]
\end{itemize}
In summary, $N(t)<0$ for every $t \in [0,9/20)\cup(9/20,1]$ and $N(9/20)=0$.

At this point, we have to check for which values of $\rho>0$ at least one of the two conditions $(a)$ or $(b)$ holds. Actually, we may note that condition $(b)$ holds for every fixed $\rho>0$. Indeed, we may take $t_\rho=9/20$ and recall that $N(t_\rho)=0$ and $P(t)>0$ for every $t \in [0,1]$. This yields
\[
\underline{F_\rho}(t_\rho) = e^{-2\rho} P(t_\rho) + e^{2\rho} N(t_\rho) = e^{-2\rho} P(t_\rho) > 0.
\]
So every hypothesis of Theorem~\ref{main_thm} is satisfied. Hence, we get that, for every fixed radius $\rho>0$, there exist at least two eigenpairs $(\lambda^+_{\rho}, u^+_{\rho}),(\lambda^-_{\rho}, u^-_{\rho})$, with $\lambda_\rho^+>0, \lambda_\rho^-<0$ and $\norm{u_\rho^\pm}=\rho$, satisfying equation~\eqref{BVPex}. Moreover, we have the following estimates:
\[
\frac{\rho}{\max\{\norm{\underline{F_\rho}},\norm{\overline{F_\rho}}\}} \leq |\lambda_\rho^\pm| \leq \frac{\rho}{\underline{F_\rho}(t_\rho)}.
\]
Actually, $\underline{F_\rho}$ is continuous, so it admits an absolute maximum point $t_\rho^\text{max} \in [0,1]$ and it happens that $\underline{F_\rho}(t_\rho^\text{max})=\max_{[0,1]}\underline{F_\rho}>0$. Both these facts mean that we may consider the best upper estimate obtained from condition $(b)$ for the chosen minorant
\[
|\lambda_\rho^\pm| \leq \frac{\rho}{\max_{[0,1]}\underline{F_\rho}},
\]
and hence the following two-sided estimate
\begin{equation}\label{eigenplot_exa2}
    a(\rho):=\frac{\rho}{\max\{\norm{\underline{F_\rho}},\norm{\overline{F_\rho}}\}} \leq |\lambda_\rho^\pm| \leq \frac{\rho}{\max_{[0,1]}\underline{F_\rho}}=:b(\rho).
\end{equation}
\end{ex}

\begin{figure}
    \centering
    \includegraphics[width=0.5\linewidth]{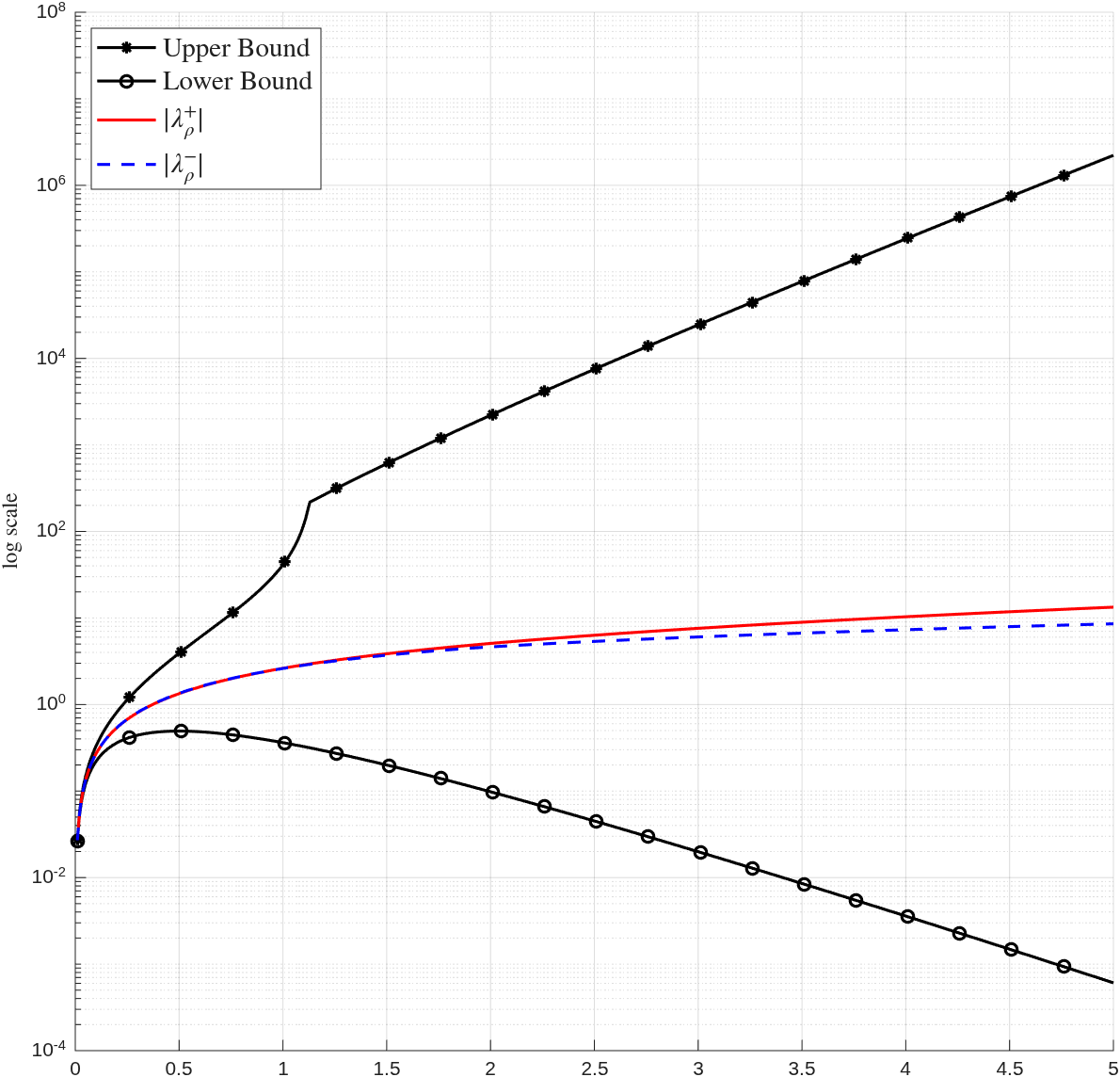}
    \caption{Approximation of the eigenvalues together with the theoretical bounds for $\rho \in (0,5]$; the y-axis is in log-scale.}
    \label{fig:eigenplot_exa2}
\end{figure}

Figure~\ref{fig:eigenplot_exa2} shows the lower and upper bounds presented in~\eqref{eigenplot_exa2} and numerical approximations of the eigenvalues $\lambda_\rho^\pm$ for a range of values of $\rho$. Such approximations have been obtained in MATLAB with a script that is an edit of the one presented in~\cite{Vel}.

\section*{Acknowledgements}
G.~Infante and G. A. Veltri are members  of the Gruppo Nazionale per l'Analisi Matematica, la Probabilit\`a e le loro Applicazioni (GNAMPA) of the Istituto Nazionale di Alta Matematica (INdAM), of the UMI Group TAA and of the ``The Research Italian network on Approximation (RITA)''.

\section*{Funding}
G.~Infante has been partially supported by the GNAMPA.

\section*{Conflicts of interest}
The authors declare no conflict of interest.

\section*{Contribution statement}
All authors contributed equally to this manuscript.

\section*{Use of AI-assisted technologies}
All mathematical ideas, results, and proofs in this manuscript were conceived and developed entirely by the authors. During the revision of the manuscript, ChatGPT 6.2 Sol (OpenAI) was used to assist with language editing, bibliographic exploration, and checks for mathematical consistency. Gemini AI (Google) was used to adapt the MATLAB script presented in~\cite{Vel} to produce Figures~\ref{fig:eigenplot_exa1} and~\ref{fig:eigenplot_exa2}. Full mathematical and numerical verification was performed by the authors, who take responsibility for the final content of the manuscript.

\end{document}